\documentclass[11pt]{article}

\usepackage[margin=1in]{geometry}
\usepackage{amsmath,amssymb,amsthm}
\usepackage[T1]{fontenc}
\usepackage{lmodern}
\usepackage{microtype}
\usepackage{xcolor}
\usepackage{tikz}
\usepackage{hyperref}
\usepackage[capitalise,nameinlink,noabbrev]{cleveref}
\hypersetup{
  colorlinks=true,
  linkcolor=blue!55!black,
  citecolor=blue!55!black,
  urlcolor=blue!55!black,
  pdftitle={Discounted domination and the limit points of its thresholds},
  pdfauthor={Julian Allagan, Shanzhen Gao, Kevin Pereyra}
}

\newtheorem{theorem}{Theorem}[section]
\newtheorem{proposition}[theorem]{Proposition}
\newtheorem{lemma}[theorem]{Lemma}
\newtheorem{corollary}[theorem]{Corollary}
\theoremstyle{definition}
\newtheorem{definition}[theorem]{Definition}
\newtheorem{example}[theorem]{Example}

\DeclareMathOperator{\tr}{tr}
\newcommand{\J}{\mathcal J}
\DeclareMathOperator{\lf}{lf}
\DeclareMathOperator{\vol}{vol}
\DeclareMathOperator{\arcosh}{arcosh}

\newcommand{\one}{\mathbf{1}}
\newcommand{\HH}{\mathcal H}
\newcommand{\EE}{\mathcal E}
\newcommand{\dint}{\delta^{\mathrm{int}}_{\lambda,\tau}}
\DeclareMathOperator{\avg}{av}
\newcommand{\Xlo}{\underline{X}}
\newcommand{\Xup}{\overline{X}}

\title{Discounted domination and the limit points of its thresholds}
\author{\large Julian Allagan$^{1,\ast}$, Shanzhen Gao$^{2}$ and Kevin Pereyra$^{3}$\\[6pt]
\small $^{1}$Department of Mathematics, University of Maryland Eastern Shore, Princess Anne, MD 21853, USA\\
\small $^{2}$Department of Computer Information Systems, Virginia State University, Petersburg, VA 23806, USA\\
\small $^{3}$Departamento de Matem\'atica, Universidad Nacional de San Luis, San Luis 5700, Argentina\\[4pt]
\small $^{1}$\href{mailto:jallagan@umes.edu}{\texttt{jallagan@umes.edu}},\quad
$^{2}$\href{mailto:sgao@vsu.edu}{\texttt{sgao@vsu.edu}},\quad
$^{3}$\href{mailto:kdpereyra@unsl.edu.ar}{\texttt{kdpereyra@unsl.edu.ar}}\\[2pt]
\small $^{\ast}$Corresponding author}
\date{}

\makeatletter
\renewenvironment{proof}[1][\proofname]{\par
  \pushQED{\qed}\normalfont\topsep6pt plus 6pt\relax
  \trivlist\item[\hskip\labelsep\bfseries #1\@addpunct{.}]\ignorespaces
}{\popQED\endtrivlist\@endpefalse}
\makeatother
\begin{document}
\maketitle
\begin{abstract}
A walk on a hypergraph stops when it first draws an edge meeting a source set $S$. We minimise $|S|$ subject to $\mathbb E_v[\lambda^{T_S}]\ge\tau$ at every vertex, where $T_S$ is the stopping time and $0<\lambda<1$. For fixed $\Delta\ge3$, let $\mathcal J$ consist of the thresholds at which this minimum increases on some finite connected $\Delta$-regular graph. Above $\lambda(\Delta-2)/(\Delta-2\lambda)$, the set $\mathcal J$ is a strictly decreasing sequence converging to that value. For every sufficiently small $\varepsilon>0$, the closure of $\mathcal J$ contains an interval of length at least $c\varepsilon$ in $(0,\varepsilon)$, where $c=c(\Delta,\lambda)>0$. For hypergraphs of bounded degree and rank, we determine the exact interval on which the minimum always equals the distance-$r$ domination number. A weighted count of the distance layers gives a volume bound. We characterise the thresholds of equality and prove a uniform gap at every other threshold.
\end{abstract}



\section{Introduction}\label{sec:intro}

A walk starting at one end of a path of length two reaches the other end in two steps with probability $1/2$. Attach a new leaf to the middle vertex and make both the old target and the new leaf sources. The distance to the nearest source is unchanged, but the probability of a hit in two steps is now $2/3$. When can one ignore such differences in choosing a smallest set of sources?

Here is the problem for a hypergraph. At a vertex outside $S$ draw an incident edge uniformly. If the edge meets $S$, stop. Otherwise move to a uniformly chosen other vertex of the edge and repeat. Write $T_S$ for the number of draws, with $T_S=0$ at a source. Given $0<\lambda<1$ and $0<\tau\le\lambda$, we seek a smallest set $S$ for which
\[
                 h_v^S=\mathbb E_v[\lambda^{T_S}]\ge\tau
                 \qquad(v\in V).
\]
Call such a set feasible and write $\dint$ for its minimum size. The stopping rule comes from radio hitting~\cite{avin2014}, with the convention here that the walk moves on every unsuccessful draw. In a graph this is discounted hitting domination~\cite{paper1}. Only the first hit counts. In exponential domination~\cite{dankelmann2009} the contributions of individual sources are summed.

On a given graph the minimum is a step function of $\tau$. At which thresholds can it jump? Fix $\lambda$ and an integer $\Delta\ge3$. For a finite connected $\Delta$-regular graph $G$ and $1\le k<|V(G)|$, put
\[
 J_k(G)=\max_{|S|=k}\min_{v\in V(G)}h_v^S .
\]
Thus some set of $k$ sources is feasible at $\tau=J_k(G)$ and no such set works at any larger threshold. Let $\J$ be the set of these values over all such $G$ and $k$. The largest elements of $\J$ form a decreasing sequence, one for each possible order of a path left outside $S$ (\cref{thm:forest}). Near zero the picture is different.

\begin{theorem}\label{thm:jumps}
For each $\Delta\ge3$ and $0<\lambda<1$ there are constants $c,\varepsilon_0>0$ such that, for $0<\varepsilon<\varepsilon_0$, the closure of $\J$ contains a closed interval of length at least $c\varepsilon$ in $(0,\varepsilon)$.
\end{theorem}

Questions of this kind go back to Hoffman~\cite{hoffman1972}, who determined the limit points of the largest eigenvalues of graphs up to $\sqrt{2+\sqrt5}$. Shearer~\cite{shearer} answered a question of Hoffman by showing that every number from $\sqrt{2+\sqrt5}$ onwards is such a limit point. For $\Delta$-regular graphs the largest eigenvalue is always $\Delta$. Alon and Wei~\cite{alonwei} proved that the limit points of the second largest one, along growing sequences of such graphs, fill the interval $[2\sqrt{\Delta-1},\Delta]$. Dong and McKenzie~\cite{dong2026} extended this result to the joint limits of the first $k$ eigenvalues for every fixed $k\ge2$. In these spectral problems one seeks graphs with prescribed limiting eigenvalues. A threshold in $\J$ is the outcome of an optimisation over $S$. A graph with a prescribed set of sources may have the desired least support and still tell us nothing, since another set of the same size may do better.

The proof of \cref{thm:jumps} starts with two rooted trees. Changing the value at the parent has the same effect at either root, although the two root values differ. We can therefore vary the contribution of one branch without changing the coefficients in the equations for the rest of the graph. This gives an interval of values. To make them values of the minimum, we attach at each remaining place a graph that must contain a source of its own. All the available sources are then spent, and none is left to improve the placement.

For larger thresholds the problem is closely related to distance, where the corresponding question is classical. Meir and Moon~\cite{meirmoon1975} showed that on a tree the minimum number of radius-$r$ balls needed to cover the vertices equals the maximum number of vertices at pairwise distance greater than $2r$. On an arbitrary graph, if each ball has at most $M$ vertices, at least $n/M$ balls are needed. Equality requires a partition into balls of size $M$. This is the familiar count for perfect codes, first in the cube~\cite{hamming1950} and later in graphs~\cite{biggs1973}. For a walk even a very distant source can contribute. There is no evident reason for the same count to apply.

For graphs of maximum degree at most $\Delta$, Allagan, Pereyra and Massey~\cite[Theorem~3.4]{paper1} proved that
\begin{equation}\label{eq:old}
                 \lambda^{r+1}<\tau\le (\lambda/\Delta)^r
\end{equation}
suffices for feasibility to coincide with distance-$r$ domination. Indeed, one can follow a shortest path to a source, and no walk can hit sooner than the distance allows. The two estimates leave out different parts of the walk. The bound $(\lambda/\Delta)^r$ counts just one way of arriving, while $\lambda^{r+1}$ allows every walk to arrive as early as possible. For $\Delta=3$, $r=2$ and $\lambda=1/4$, \eqref{eq:old} gives an empty interval. The exact interval is
\[
                         1/139<\tau\le 1/118 .
\]

Two questions arise. For which thresholds are the feasible sets precisely the distance-$r$ dominating sets? For which thresholds do the two minimum sizes agree on every hypergraph? A distance-$r$ dominating set that fails the test need not be the only one of its size. Even a sharp estimate for a specified set therefore leaves the second question open.

The same interval is necessary and sufficient in both questions, even if we restrict to linear $\rho$-uniform $\Delta$-regular hypergraphs (\cref{thm:distance-recovery}). The two endpoints come from opposite placements of the sources on a tree. To rule out every placement of a given size at the upper end, we sum the equations with weights chosen to cancel the inner layers of a full ball. At the lower end we need to prevent a source from being moved towards an uncovered vertex. The construction there uses sets of vertices that require their full share of sources even when every outside vertex is available.

The weighted count gives more than the endpoint. With a change of variable in $\tau$, the bound interpolates linearly between successive ball sizes. Which points of a line segment can be attained? The answer depends on the possible averages at a single boundary vertex. Only finitely many points on each segment can occur, and at every other fixed point there is a gap independent of the order of the hypergraph (\cref{thm:attain}). At a whole ball the same calculation controls both the uncovered vertices and the overlap of the balls.

At distance one we may count how many incident edges meet $S$. This gives the intervals for multiple domination in \cref{sec:incidence}. On regular graphs it also gives the sequence at the top of $\J$, with which \cref{sec:cubic} begins. The rest of that section proves \cref{thm:jumps}.

\section{The interaction walk}\label{sec:model}

Let $\HH=(V,\EE)$ be a finite hypergraph with $V\ne\varnothing$, no isolated vertices and distinct edges of size at least two. The \emph{degree} $d(v)$ is the number of edges containing $v$, and the \emph{rank} is the largest edge size. Throughout, $\Delta$ and $\rho$ are integers with $d(v)\le\Delta$ for all $v$ and $|e|\le\rho$ for all $e$. The hypergraph is \emph{$\Delta$-regular} if every degree equals $\Delta$, \emph{$k$-uniform} if every edge has $k$ vertices, and \emph{linear} if any two distinct edges share at most one vertex. A graph is a $2$-uniform hypergraph. Two distinct vertices are \emph{adjacent} if some edge contains both. Distances $d_\HH(u,v)$, closed balls and components refer to the resulting graph on $V$, with $d_\HH(u,v)=\infty$ in different components.

Fix $\lambda\in(0,1)$, the \emph{discount}, and $S\subseteq V$, whose elements are the \emph{sources}. An edge is \emph{verified} if it meets $S$ and \emph{missed} otherwise. For the walk defined in \cref{sec:intro}, write $E_1,E_2,\ldots$ for the edges drawn. If $v\notin S$, then $T_S=\min\{t\ge1:E_t\cap S\ne\varnothing\}$, where $\min\varnothing=\infty$. Recall that $T_S=0$ at a source. The \emph{support} of $v$ is
\[
 h_v^S:=\mathbb E_v\!\left[\lambda^{T_S}\right],\qquad \lambda^\infty:=0 .
\]
In particular $h^{\varnothing}=0$.

\begin{definition}\label[definition]{def:dint}
For $\tau\in(0,1]$, a set $S$ is \emph{feasible}, or an \emph{$(\lambda,\tau)$-interaction-dominating set} of $\HH$, if $\min_{v\in V}h_v^S\ge\tau$. The \emph{source number} is
\[
 \dint(\HH):=\min\{|S|:S\text{ is feasible}\}.
\]
\end{definition}

For $v\notin S$, conditioning on the first drawn edge and, when it is missed, on the next vertex gives
\begin{equation}\label{eq:equilibrium}
 h_v^S=\frac{\lambda}{d(v)}\sum_{e\ni v}\left[\one_{\{e\cap S\ne\varnothing\}}
 +\one_{\{e\cap S=\varnothing\}}\frac1{|e|-1}\sum_{u\in e\setminus\{v\}}h_u^S\right],
 \qquad h_u^S=1\ (u\in S).
\end{equation}
We say that a verified edge \emph{contributes} $1$ at $v$, and that a missed edge contributes the mean support of its other vertices.

\begin{lemma}[First-step comparison]\label[lemma]{thm:equilibrium}
With the source values fixed at $1$, the right side of \eqref{eq:equilibrium} defines an increasing affine map $F$ with Lipschitz constant at most $\lambda$ in the maximum norm. Its unique fixed point is $h^S$. Moreover $x\le F(x)$ implies $x\le h^S$, and $x\ge F(x)$ implies $x\ge h^S$. In particular $0\le h_v^S\le\lambda$ for $v\notin S$.
\end{lemma}
\begin{proof}
The coefficients are nonnegative and each row sum is at most $\lambda$. Iteration converges to the unique fixed point, monotonically from either of the stated initial bounds. First-step conditioning identifies the fixed point.
\end{proof}

We call $x$ a \emph{subsolution} or a \emph{supersolution} in the two respective cases. Hence for $\tau>\lambda$ only $V$ is feasible, so $\dint=|V|$ there. From now on we assume $0<\tau\le\lambda$, except where the sharpness of an upper endpoint is tested at $\tau>\lambda$.

A \emph{transversal} is a set meeting every edge~\cite{berge1989}. Every transversal is feasible, since it gives support $\lambda$ to each non-source, and $V$ minus one vertex is a transversal. Every component needs a source, and $\dint$ is nondecreasing in $\tau$. Moreover $h_v^S$ is nondecreasing in $S$. To see this, let the walk from $v$ run without stopping, and record its edges. For each $S$ stop at time zero if $v\in S$, and otherwise at the first draw meeting $S$. On every trajectory a larger set is met no later.

The walk observed only at its successive vertices, with stopping suppressed, has transition matrix
\begin{equation}\label{eq:naive}
 \Pi_{\HH}(v,u)=\frac1{d(v)}\sum_{e\ni u,v}\frac1{|e|-1}\quad(u\ne v),\qquad \Pi_{\HH}(v,v)=0 .
\end{equation}

For a graph this is the ordinary random walk and a hit is a visit to $S$. In a hypergraph an edge can meet $S$ even if the move along it would have avoided $S$. We shall use only the part of \eqref{eq:naive} coming from missed edges.

\section{The distance domination interval}\label{sec:recovery}

Let $r\ge1$ be an integer. A set is \emph{distance-$r$ dominating} if every vertex is within distance $r$ of it, and $\gamma_r$ is the least size of such a set~\cite{meirmoon1975}. We write $\gamma=\gamma_1$ for the domination number~\cite{haynes1998} and $\tr$ for the least size of a transversal. For the case $\gamma=\tr$ see~\cite{arumugam2013}. Throughout Sections~\ref{sec:recovery}--\ref{sec:incidence} we assume $\Delta,\rho\ge2$ unless stated otherwise. If $\Delta=1$, the edges partition $V$, and for $0<\tau\le\lambda$ feasibility and distance-$r$ domination both mean meeting every edge. Take the distance to the empty set to be infinite. Put $a=\rho-1$ and $b=\Delta-1$, and write
\[
 \avg(x,y)=\frac{x+(a-1)y}{a},\qquad d_\HH(v,S)=\min_{u\in S}d_\HH(v,u).
\]

There are two natural ways to place the sources in a rooted tree. Put a source at the root and ask how little support a vertex at depth $r$ can have. Or leave levels $0,\ldots,r$ free of sources and ask how much support can reach the root from level $r+1$. In either calculation an edge towards the root has one parent and $a-1$ other children besides the current vertex. Their mean is $\avg(x,y)$ if the parent has value $x$ and the children value $y$.

For the first calculation we keep the walk at level $r$ whenever it tries to move farther out. Define $u_1,\ldots,u_r$ by
\begin{equation}\label{eq:lower}
 \begin{aligned}
 u_{r+1}&=u_r,& \Delta u_1&=\lambda(1+b u_2),\\
 &&\Delta u_i&=\lambda\big(\avg(u_{i-1},u_i)+b u_{i+1}\big)
                         &&(2\le i\le r).
 \end{aligned}
\end{equation}
For the second, every outward edge at level $r$ meets a source. Define $z_0,\ldots,z_r$ by
\begin{equation}\label{eq:upper}
 z_{r+1}=1,\qquad z_0=\lambda z_1,\qquad
 \Delta z_i=\lambda\big(\avg(z_{i-1},z_i)+b z_{i+1}\big)
                   \quad(1\le i\le r).
\end{equation}
Put $U_r=u_r$ and $D_r=z_0$. After fixing $z_{r+1}$ and replacing $u_{r+1}$ by $u_r$, the simultaneous updates are contractions with nonnegative row sums at most $\lambda$, so both systems have unique solutions. Moreover
\[
   1>u_1>\cdots>u_r>0,\qquad 0<z_0<\cdots<z_r<1.
\]
Indeed, iteration from zero stays in the unit cube, the positive boundary terms propagate to every coordinate, and the equations then give all interior values at most $\lambda$. Starting with $u_{r+1}=u_r$, if $u_{i+1}\le u_i$ for some $2\le i\le r$, then $\avg(u_{i-1},u_i)>u_i$ and hence $u_{i-1}>u_i$. In the opposite direction $z_0<z_1$, and $z_{i-1}<z_i$ forces $z_{i+1}>z_i$ by \eqref{eq:upper}.

\begin{theorem}[Exact distance intervals]\label{thm:distance-recovery}
On hypergraphs of degree at most $\Delta$ and rank at most $\rho$, each of the following assertions is equivalent to $D_r<\tau\le U_r$.

\textup{(i)} For every such hypergraph the feasible sets are precisely its distance-$r$ dominating sets.

\textup{(ii)} For every such hypergraph $\dint=\gamma_r$.

\noindent Both equivalences persist on restricting to linear $\rho$-uniform $\Delta$-regular hypergraphs.
\end{theorem}

The interval is understood to be empty if $D_r\ge U_r$. At $U_r$ we need a lower bound for every vertex of a covered hypergraph. At $D_r$ one uncovered vertex suffices for an upper bound. The proof is in two parts. In \cref{subsec:comparison} we show that (i) and (ii) hold for $D_r<\tau\le U_r$. That they fail outside this interval is proved in \cref{subsec:lower-sharp}, since it uses \cref{thm:volume} and \cref{lem:switch}.

\subsection{Comparison on the distance layers}\label{subsec:comparison}

\begin{proof}[Proof of \cref{thm:distance-recovery}, sufficiency]
Let $S$ be distance-$r$ dominating. Assign $u_i$ to the vertices at distance $i$ from $S$ and $1$ to those in $S$. At level one some edge is verified and every other edge contributes at least $u_2$. At level $i\ge2$ an edge towards $S$ contains a vertex at level $i-1$, and every other vertex on it has level at most $i$, so its mean is at least $\avg(u_{i-1},u_i)$. A smaller edge gives the closer vertex at least as much weight. Each remaining edge contributes at least $u_{i+1}$. Averaging over fewer than $\Delta$ edges can only increase these lower bounds, since the distinguished lower bound is largest. Thus \eqref{eq:lower} gives a subsolution and every support is at least $U_r$.

Conversely, take a vertex $o$ at distance greater than $r$ from $S$. On its ball of radius $r$ assign $z_i$ at distance $i$ from $o$, and assign $1$ elsewhere. At $o$ every edge contributes at most $z_1$. At level $i\ge1$ an edge towards $o$ is missed, since all its vertices are within distance $i$ of $o$, and it contributes at most $\avg(z_{i-1},z_i)$. Every other edge contributes at most $z_{i+1}$, including at the boundary. The distinguished upper bound is smallest, so the upper bound with $\Delta$ edges applies. Equation~\eqref{eq:upper} gives a supersolution, and $h_o^S\le D_r$.
\end{proof}

\subsection{A bound for all placements of the sources}\label{subsec:weights}

Suppose we have a covering by disjoint balls of radius $r$, each as large as possible. Moving the centres might improve the minimum support. To exclude this possibility we count vertices at each distance from an arbitrary set of sources. Put
\[
 \sigma_i=\Delta a(ab)^{i-1}\quad(i\ge1),\qquad
 M_r=1+\sum_{i=1}^r \sigma_i\quad(r\ge0).
\]
At most $\sigma_i$ vertices lie at distance $i$ from a given vertex, since after the first edge there are at most $b$ new incident edges and $a$ choices in each. A closed radius-$r$ ball therefore has at most $M_r$ vertices.

For $V'\subseteq V$ write $\vol(V')=\sum_{v\in V'}d(v)$. Put $U_0=1$ and
\[
 \beta(\tau)=\frac{\lambda(1-\tau)}{\tau(1-\lambda)}\qquad(0<\tau\le1),
\]
a decreasing function with $\beta(U_0)=0$. We shall see that $\beta(U_r)$ increases to infinity with $r$. Let $\Phi$ be the continuous function on $[0,\infty)$ that is linear between consecutive points $\beta(U_r)$ and has $\Phi(\beta(U_r))=M_r$ for $r\ge0$.

\begin{theorem}[Volume bound]\label{thm:volume}
Let $\HH$ have degree at most $\Delta$ and rank at most $\rho$, and let $S$ be feasible at $\tau$, where $0<\tau\le\lambda$. Then
\[
                 \vol(V)\le\Phi(\beta(\tau))\vol(S).
\]
In particular $\vol(S)\ge\vol(V)/M_r$ if $\tau=U_r$. For every $r\ge1$ there is a linear $\rho$-uniform $\Delta$-regular hypergraph with equality at $\tau=U_r$.
\end{theorem}
\begin{proof}
We may suppose that $S\ne V$. On $V\setminus S$ let $\Pi_S$ be the matrix in \eqref{eq:naive} with only the missed edges retained. Write $h$ for the restriction of $h^S$ to this set and $c_v$ for the number of verified edges at $v$. Then
\[
 d(v)\Pi_S(v,u)=\sum_{\substack{e\ni u,v\\ e\cap S=\varnothing}}\frac1{|e|-1}\quad(u\ne v),\qquad
 d(v)\bigl((I-\lambda \Pi_S)h\bigr)_v=\lambda c_v .
\]
The first expression is symmetric in $u$ and $v$. Let $w$ be a nonnegative vector equal to $1$ at distance one from $S$, and put $g=(I-\lambda \Pi_S)w$, $W=\sum_{v\notin S}d(v)w(v)$ and $C=\sum_{v\notin S}c_v$. Since $c$ vanishes beyond distance one, symmetry gives
\[
 \sum_{v\notin S}d(v)g(v)h_v=\lambda C,\qquad
 \sum_{v\notin S}d(v)g(v)=(1-\lambda)W+\lambda C .
\]
Subtracting $\tau$ times the second equation from the first, we obtain
\begin{equation}\label{eq:dual}
 W=\beta(\tau)\,C-\frac1{\tau(1-\lambda)}\sum_{v\notin S}d(v)g(v)(h_v-\tau).
\end{equation}

We want equality when each ball is full. On such a ball the minimum occurs at the boundary, so we choose the weights to make $g$ vanish in the interior. Set $w_1=1$ and
\[
 \Delta w_1=\lambda b w_2,\qquad
 \Delta w_i=\lambda\big(\avg(w_{i-1},w_i)+b w_{i+1}\big)\quad(i\ge2).
\]
These increase, since $w_2>w_1$ and $w_{i-1}<w_i$ forces $w_{i+1}>w_i$. Fix $r\ge1$ and give $v\notin S$ the weight $w(v)=w_{\min\{r,d_\HH(v,S)\}}$, which is $w_r$ on components disjoint from $S$.

For these weights $g\ge0$. At distance one, if $r>1$, a proportion at most $b/\Delta$ of the edges is missed, and each contributes at most $w_2$. At distance $i$ with $2\le i<r$ an edge towards $S$ contributes at most $\avg(w_{i-1},w_i)$, a smaller edge giving the closer vertex more weight, and the other edges contribute at most $w_{i+1}$. A smaller degree gives the edge towards $S$ more weight. At distance at least $r$, including infinity, no weight exceeds $w_r$ and
\begin{equation}\label{eq:boundary}
                 g(v)\ge(1-\lambda)w_r>0 .
\end{equation}
As $h_v\ge\tau$, \eqref{eq:dual} gives $W\le\beta(\tau)C$. At most $\vol(S)$ edges meet $S$, each containing at most $a$ non-sources, so $C\le a\vol(S)$.

Let $L_i$ be the set of vertices at distance $i$ from $S$. Then $|L_1|\le C$, and a vertex of $L_{i-1}$ with $i\ge2$ has at most $d(v)-1\le bd(v)/\Delta$ edges meeting $L_i$. Hence
\begin{equation}\label{eq:layers}
 \vol(L_1)\le\Delta|L_1|\le\sigma_1\vol(S),\qquad
 \vol(L_i)\le\Delta|L_i|\le ab\vol(L_{i-1}),
\end{equation}
and $\vol(L_i)\le\sigma_i\vol(S)$ for all $i$. With $\Psi_r=\sum_{i=1}^r\sigma_iw_i$ this yields
\begin{align}
 W&=w_r\vol(V\setminus S)-\sum_{i=1}^{r-1}(w_r-w_i)\vol(L_i)\nonumber\\
  &\ge w_r\bigl(\vol(V)-M_r\vol(S)\bigr)+\Psi_r\vol(S).\label{eq:weight-bound}
\end{align}
Combining the bounds for $W$, we have for every $r\ge1$
\begin{equation}\label{eq:line}
 \vol(V)\le\Bigl(M_r+\frac{a\beta(\tau)-\Psi_r}{w_r}\Bigr)\vol(S).
\end{equation}

We identify $\Psi_r$ by constructing a case of equality. Grow a rooted $\rho$-uniform tree of depth $r$. The root has $\Delta$ child edges and each other internal vertex has $b$, with $a$ new children on each edge. Take copies indexed by $(\mathbb Z/\rho\mathbb Z)^b$. For each leaf position add an edge along each coordinate line of its copies. Every leaf gains $b$ edges. Two lines meet in at most one point, and a line uses at most one vertex of each tree. The result is linear, $\rho$-uniform and $\Delta$-regular.

Take all roots as sources. An edge added at the last step stays at level $r$, so the levels are still the distance layers. The supports are $u_i$ by \eqref{eq:lower}, and $g$ vanishes below level $r$. At $\tau=U_r$ every inequality above is therefore an equality. In particular $W=\Psi_r\vol(S)$ and $C=a\vol(S)$, so that
\[
                          a\beta(U_r)=\Psi_r .
\]
Since $\sigma_i\ge1$ and $w_i\ge1$, it follows that $\beta(U_r)$ increases to infinity. The coefficient in \eqref{eq:line} is affine in $\beta(\tau)$. It equals $M_r$ at $\beta(U_r)$ and, since $\Psi_r-\Psi_{r-1}=\sigma_rw_r$ with $\Psi_0=0$, it equals $M_{r-1}$ at $\beta(U_{r-1})$. Choosing $r$ with $\beta(U_{r-1})\le\beta(\tau)\le\beta(U_r)$ we obtain $\Phi(\beta(\tau))$.
\end{proof}

The slopes of $\Phi$ are $a/w_r$, so $\Phi$ is increasing and concave. In particular the selected line is the lowest of all those in \eqref{eq:line}. The bound holds for thresholds in the gaps between the intervals and where the intervals are empty. If $\HH$ is $\Delta$-regular it reads $|S|\ge n/\Phi(\beta(\tau))$.

\subsection{Equality and stability at a whole ball}\label{subsec:whole}

\begin{corollary}[Rigidity at the upper endpoint]\label[corollary]{cor:rigidity}
Let $\HH$ have degree at most $\Delta$ and rank at most $\rho$. Every set $S$ feasible at $U_r$ has $|S|\ge\vol(V)/(\Delta M_r)$. Equality holds for a feasible set exactly when $\HH$ is $\Delta$-regular and the closed radius-$r$ balls about the sources partition $V$ and have $M_r$ vertices each. Every set with these properties is feasible at $U_r$, and each vertex at distance $i$ from it has support $u_i$ for $1\le i\le r$.
\end{corollary}
\begin{proof}
The inequality follows from \cref{thm:volume} and $\vol(S)\le\Delta|S|$. Suppose that equality holds. Then every source has degree $\Delta$, and all inequalities in the proof of the theorem are equalities for $\tau=U_r$. By \eqref{eq:dual} and \eqref{eq:boundary} every vertex at distance at least $r$ has support $U_r$. A vertex farther than $r$ would have only such neighbours and hence support $\lambda U_r$, a contradiction. So $L_1,\ldots,L_r$ exhaust $V\setminus S$, and $\vol(V)=M_r\vol(S)$ forces equality throughout \eqref{eq:layers} for $i\le r$. Thus all degrees are $\Delta$ and $|V|=M_r|S|$. The balls cover $V$ and each has at most $M_r$ vertices, so they form the asserted partition.

Conversely, such a partition gives distance-$r$ domination and $|V|=M_r|S|$. Each layer has size $\sigma_i|S|$ for $1\le i\le r$. Since this is the maximum, every edge meeting a level below $r$ has $\rho$ vertices, and every outward incidence available at level $i-1$ gives $a$ distinct new vertices at level $i$, with no repetitions. Moreover an edge from level $r$ of one ball to level $r-1$ of another would place a vertex in both balls, contradicting disjointness. Thus every non-source has a unique edge towards $S$, and all remaining edges at a vertex of level $r$ stay in that level, where their sizes do not matter. The constant values on levels prescribed by \eqref{eq:lower} satisfy every equation. Uniqueness finishes the proof.
\end{proof}

The distinction between the volume bound and the cardinality bound matters here. On the path of order four take the two ends as sources and $\Delta=\rho=2$. Both inner vertices have support $U_1=\lambda/(2-\lambda)$. Thus $\vol(V)=6=3\vol(S)$, although each source has degree one and its ball has only two vertices.

A set whose closed radius-$r$ balls partition $V$ is a \emph{perfect $r$-code}~\cite{biggs1973}. When $U_r\le D_r$, feasibility at $U_r$ alone need not imply distance-$r$ domination. We can nevertheless bound the number of uncovered vertices in terms of the excess over the volume bound.

\begin{corollary}[Stability]\label[corollary]{cor:stability}
Let $\HH$ have degree at most $\Delta$ and rank at most $\rho$, and let $S$ be feasible at $U_r$ with $\vol(S)\le(1+\varepsilon)\vol(V)/M_r$. Then the set $Y$ of vertices farther than $r$ from $S$ satisfies
\[
             \vol(Y)\le\frac{\lambda\varepsilon}{1-\lambda}\vol(V).
\]
If $\HH$ is $\Delta$-regular of order $n$, the closed radius-$r$ balls about $S$ cover at least $M_r|S|-\varepsilon n/(1-\lambda)$ vertices.
\end{corollary}
\begin{proof}
Put $\tilde h_v=h_v^S-U_r\ge0$ for $v\notin S$. At $\tau=U_r$ we have $\beta(\tau)C\le\Psi_r\vol(S)$, so \eqref{eq:dual}, \eqref{eq:weight-bound} and \eqref{eq:boundary} give
\[
 \sum_{d_\HH(v,S)\ge r}d(v)\tilde h_v\le U_r\bigl(M_r\vol(S)-\vol(V)\bigr)
      \le U_r\varepsilon\vol(V).
\]
A vertex $v\in Y$ has only missed edges, and all its neighbours are at distance at least $r$. Hence $U_r\le h_v^S=\lambda(U_r+(\Pi_S\tilde h)_v)$, that is, $(\Pi_S\tilde h)_v\ge U_r(1-\lambda)/\lambda$. Multiply by $d(v)$ and sum over $Y$. By symmetry the left side is at most the sum just estimated, and the first claim follows. In the regular case the balls cover $n-|Y|$ vertices, while $M_r|S|\le(1+\varepsilon)n$. Subtraction gives the second.
\end{proof}

In particular, in the regular case one may discard at most $2\varepsilon n/(1-\lambda)$ centres to obtain pairwise disjoint balls of size $M_r$. Indeed, writing $f_v$ for the number of balls containing $v$, we have
\[
 \sum_{s\in S}(M_r-|B_r(s)|)+\sum_{v\in V}(f_v-1)_+
       =M_r|S|-\Big|\bigcup_{s\in S}B_r(s)\Big|\le\frac{\varepsilon n}{1-\lambda}.
\]
Discard the deficient balls and every ball containing a vertex with $f_v\ge2$. Such a vertex accounts for at most $2(f_v-1)$ discarded balls. One cannot in general complete the packing to a perfect code. For instance, take $\Delta=\rho=2$ and $r=1$. On $C_{3k+1}$ a dominating set of $k+1$ vertices is feasible at $U_1$, with $\varepsilon=2/(3k+1)$. Yet no partition into balls of size three exists.

\subsection{Necessity of the interval}\label{subsec:lower-sharp}

To attain $D_r$ we put sources just beyond a ball of radius $r$. We must arrange that moving even one of them into the ball leaves too few to dominate the rest of the hypergraph. The following elementary observation lets us complete degrees without introducing repeated pairs. We shall also use it to prescribe the last layer of a ball.

\begin{lemma}[Completing incidences]\label[lemma]{lem:switch}
Start with a linear hypergraph on a partitioned vertex set. Prescribe new edges by specifying how many vertices each is to have in each part. At every vertex prescribe the number of new incidences of each edge type, where the type is the list of part sizes of an edge. Suppose the totals agree for each part and type. If the final degrees, edge sizes and the number of parts are bounded, and each nonzero total is sufficiently large in terms of these bounds, the new edges can be added preserving linearity and simplicity, provided all edges have size at least two.
\end{lemma}
\begin{proof}
In the bipartite incidence graph keep the old incidences fixed. Match the new incidences arbitrarily to the prescribed places, separately for each part and type. Among all such matchings minimise first the number of parallel pairs and then the number of $4$-cycles.

If there is a parallel pair, choose one of its new incidences $xe$. Choose a new incidence $yf$ of the same part and type with both ends at distance greater than four from both ends of $xe$. This is possible since the degrees are bounded on both sides. Replacing $xe,yf$ by $xf,ye$ reduces the number of parallel pairs. Hence the incidence graph is simple.

If a $4$-cycle remains, it contains a new incidence $xe$. Make the same exchange. A new $4$-cycle using just one inserted incidence would give an old path of length three between the two distant pairs. One using both would require the deleted incidences $xe,yf$. Thus the number of $4$-cycles decreases, a contradiction.
\end{proof}

\begin{proof}[Proof of \cref{thm:distance-recovery}, necessity]
For $\tau>U_r$ use the construction in the proof of \cref{thm:volume}, of order $n=M_rs$. Its $s$ roots dominate at distance $r$. For $\tau\le\lambda$ a feasible set has at least $n/\Phi(\beta(\tau))>s$ vertices, since $\Phi$ is strictly increasing. For $\tau>\lambda$ only $V$ is feasible.

Suppose now that $\tau\le\min\{D_r,U_r\}$. If $\Delta=\rho=2$, a single source on $C_{2r+2}$ gives the values $z_i$ at distance $i$ from its antipode, by \eqref{eq:upper}. No one vertex dominates at distance $r$. We may therefore exclude this case.

Put $n_0=\sum_{i=0}^{r-1}(ab)^i$, so $M_r=1+\Delta a\,n_0$. We first build an auxiliary hypergraph $\mathcal K$ with $m$ roots, for $m$ sufficiently large. Start with $m$ disjoint trees as in the proof of \cref{thm:volume}, omitting one child edge and all its descendants at one root $s_0$. Then
\[
 |\mathcal K|=mM_r-a\,n_0,\qquad n_1=(\Delta m-1)a(ab)^{r-1}
\]
where $|\mathcal K|$ is the number of vertices and $n_1$ the number of leaves at depth $r$. Let $\ell$ be the least nonnegative residue of $bn_1$ modulo $\rho$. Add edges of size $\rho$ on the leaves, giving each $b$ new incidences except for $\ell$ distinct leaves which receive $b-1$. This is possible by \cref{lem:switch}, since $bn_1-\ell$ is divisible by $\rho$ and tends to infinity. Only $s_0$ and these $\ell$ leaves now lack an incidence.

We choose $m$ so that
\[
                         a+1+\ell\le\Delta a.
\]
For $\Delta\ge3$ this follows from $\ell\le a$. For $\Delta=2$ we have $\rho\ge3$ and $bn_1\equiv(-1)^r(2m-1)\pmod\rho$. We can make $\ell=0$ for odd $\rho$ and $\ell=1$ for even $\rho$, in either case for arbitrarily large $m$.

Complete the missing incidences by edges each meeting $\mathcal K$ in just one vertex. Whatever lies outside $\mathcal K$, any distance-$r$ dominating set must contain at least $m$ vertices of $\mathcal K$. Indeed, on a shortest path from outside consider the last entry into $\mathcal K$. From the point of entry at most $r-1$ steps remain inside, with at most $b$ choices of a first edge. Thus at most $n_0$ vertices can be reached per entry point. The number that must be covered from within is at least
\[
             |\mathcal K|-(1+\ell)n_0
             =mM_r-(a+1+\ell)n_0\ge (m-1)M_r+1 .
\]
Each chosen vertex covers at most $M_r$ vertices, even allowing paths that leave $\mathcal K$.

Now grow a full rooted tree to depth $r$. At each leaf add $b$ edges, each consisting of the leaf and the distinguished roots $s_0$ of $a$ fresh copies of $\mathcal K$. Take $\rho$ copies of this whole construction. For each remaining deficient leaf in an auxiliary copy add one edge through its $\rho$ corresponding copies. These last edges are disjoint and each meets any previous edge at most once. The resulting hypergraph is linear, $\rho$-uniform and $\Delta$-regular.

Select all $m$ roots in each copy of $\mathcal K$ and no other vertices. On the central trees the values are exactly $z_i$ by \eqref{eq:upper}. On the auxiliary copies every vertex is within distance $r$ of a selected root. The lower comparison applies there because every edge to a central tree already meets a source, and the other new edges join leaves at depth $r$. Thus the set is feasible. A distance-$r$ dominating set of at most this size would spend all its vertices in the auxiliary copies. The central roots are at distance $r+1$ from the nearest such copy, a contradiction. This proves failure of (ii), hence also of (i), throughout the complement of the stated interval.
\end{proof}

\subsection{The first two radii}\label{subsec:radii}

\begin{example}[A radius-two interval]\label[example]{ex:radius}
For graphs with $\Delta=3$ and $\lambda=1/4$, the sufficient condition $\lambda^{r+1}<\tau\le(\lambda/\Delta)^r$ in \eqref{eq:old} would require $1/64<\tau\le1/144$ at radius two and is therefore empty. In \eqref{eq:lower} we have $u_1=10u_2$ and $12u_1=1+2u_2$. In \eqref{eq:upper} the values $z_0,z_1,z_2,z_3$ are in the ratio $1:4:47/2:139$. Thus the exact interval is $1/139<\tau\le1/118$.
\end{example}

\begin{corollary}[Ordinary domination]\label[corollary]{thm:dom-sharp}
Put $\theta=\lambda(\Delta-1)/(\Delta-\lambda)$. At radius one the exact interval is
\begin{equation}\label{eq:ordinary}
 D_1=\frac{\lambda^2(\Delta-1)(\rho-1)}
 {\Delta(\rho-1)-\lambda(\rho-2+\lambda)}
 <\tau\le U_1=\frac{\lambda}{\Delta-(\Delta-1)\lambda}.
\end{equation}
With no rank bound it is $\lambda\theta\le\tau\le U_1$. The first interval is nonempty precisely when $\lambda((\rho-1)(\Delta-1)^2-1)<(\rho-1)\Delta$, and the second precisely when $\lambda(\Delta-1)^2\le\Delta$.
\end{corollary}
\begin{proof}
Solving \eqref{eq:lower} and \eqref{eq:upper} for $r=1$ gives \eqref{eq:ordinary}. The lower endpoint increases strictly to $\lambda\theta$ as $\rho$ grows. Every finite hypergraph has finite rank, so equality at this limit is allowed. Below the limit choose a finite rank with $D_1\ge\tau$. The two nonemptiness tests follow by clearing positive denominators and cancelling $1-\lambda$.
\end{proof}

For $r\ge2$ there is no nonempty interval valid with degree bounded and rank arbitrary. Indeed \eqref{eq:lower} gives $\Delta u_2\le\lambda(u_1/a+(\Delta-1/a)u_2)$, so $U_r\le u_2\to0$ as $\rho\to\infty$. For fixed $\Delta,\rho,r$ the interval is nonempty for sufficiently small $\lambda$, since $D_r\le\lambda^{r+1}$ by the tree construction and $U_r\ge\lambda^r/(\Delta^r a^{r-1})$ by following a shortest route in the regular construction.

\section{When is the volume bound sharp?}\label{sec:gaps}

The straight line joining two successive ball sizes has a natural interpretation. In the count, the first $r-1$ layers have their full volume and only the last layer varies. One might expect to realise every intermediate value by varying the size of this layer. There is a further restriction. Every vertex in the last layer must have the same support, and there are only finitely many ways in which it can receive support from the preceding layer.

Fix $r\ge1$ and $U_r\le\tau<U_{r-1}$, still with $\tau\le\lambda$. Set $x_0=1$, $x_r=\tau$. For $r\ge2$ solve the first $r-1$ equations of \eqref{eq:lower} with this boundary value. Put
\begin{equation}\label{eq:alpha}
 A_r(\tau)=\frac{(1-\lambda)\tau}{\lambda(x_{r-1}-\tau)},\qquad
 \Phi_\tau=\Phi(\beta(\tau)).
\end{equation}
In particular $A_1(\tau)=1/\beta(\tau)$. Define the finite sets
\[
 \mathcal A_1=\left\{\frac{k}{d}:1\le k\le d\le\Delta\right\},\qquad
 \mathcal A_r=\left\{\frac1d\sum_{s=1}^a\frac{k_s}{s}:
 k_s\in\mathbb Z_{\ge0},\ 1\le\sum_s k_s\le d\le\Delta\right\}
 \quad(r\ge2),
\]
where $k,d$ are integers. The summand $1/s$ is the weight of a single predecessor in an edge of size $s+1$.

\begin{theorem}[Attainment and a uniform gap]\label{thm:attain}
Among hypergraphs of degree at most $\Delta$ and rank at most $\rho$, equality in
$\vol(V)\le \Phi_\tau\vol(S)$ is possible for a feasible set if and only if $A_r(\tau)\in\mathcal A_r$. In this case equality is possible on a linear hypergraph. Otherwise there is a constant $\eta>0$, depending only on $\Delta,\rho,\lambda,\tau$, such that every feasible set satisfies
\[
                     \vol(V)\le (\Phi_\tau-\eta)\vol(S).
\]
The same assertions hold for $\rho$-uniform $\Delta$-regular hypergraphs on replacing $\mathcal A_r$ by
\[
 \mathcal A_r^{\rm reg}=
 \begin{cases}
 \{k/\Delta:1\le k\le\Delta\},&r=1,\\
 \{k/(a\Delta):1\le k\le\Delta\},&r\ge2,
 \end{cases}\qquad k\in\mathbb Z .
\]
In either class only finitely many thresholds on each segment admit equality.
\end{theorem}

\begin{proof}
For $r\ge2$ the solution inside the boundary is affine in $\tau$, by the same contraction as before. At $\tau=U_{r-1}$ we have $x_{r-1}=\tau$, while at $\tau=0$ we have $x_{r-1}>0$. Thus $x_{r-1}>\tau$ throughout the half-open segment. Working backwards in the equations gives $1>x_1>\cdots>x_{r-1}>\tau$. In particular $A_r$ increases strictly, since $x_{r-1}$ is affine with positive constant term. For $r=1$ the same monotonicity is immediate.

We first bound the loss in the weighted count. Write $L_{<r}=\bigcup_{1\le i<r}L_i$, $L_{\ge r}=V\setminus(S\cup L_{<r})$, and let $x$ take value $x_i$ on $L_i$ for $i<r$ and $\tau$ on $L_{\ge r}$. We use $h=h^S$ and the weights of \cref{thm:volume}. Set
\[
 \Omega=\Phi_\tau\vol(S)-\vol(V),\qquad\tilde h_v=h_v-\tau\quad(v\notin S).
\]
In what follows the constants in $\mathrm O(\cdot)$ depend only on the fixed parameters. By \eqref{eq:dual} and \eqref{eq:weight-bound},
\begin{equation}\label{eq:budget}
    \sum_{v\notin S} d(v)g(v)\tilde h_v\le\tau(1-\lambda)w_r \Omega.
\end{equation}
Consequently $\sum_{v\in L_{\ge r}}d(v)\tilde h_v\le\tau\Omega$ by \eqref{eq:boundary}. On $L_{<r}$ comparison with boundary values at least $\tau$ gives $h\ge x$, by the argument of \cref{subsec:comparison}. If $L_{<r}$ is nonempty then $\tilde h_v\ge x_{r-1}-\tau>0$ there.

Call a vertex of $L_{<r}$ exceptional if $g(v)>0$. The positive values of $g$ have a positive lower bound, since there are only finitely many possible lists of neighbour weights on the incident edges. Since also $\tilde h_v\ge x_{r-1}-\tau$ on $L_{<r}$, the budget \eqref{eq:budget} shows that the exceptional vertices have total degree $\mathrm O(\Omega)$. At every other vertex of $L_{<r}$ we have $F(x)_v=x_v$, where $F$ is the map in \cref{thm:equilibrium}. Indeed, equality in the comparison for $w$ requires degree $\Delta$, just one edge towards $S$, and all other edges going entirely to the next layer apart from the vertex itself. At level one the distinguished edge meets $S$. At levels $i\ge2$ it has size $\rho$, with one predecessor and $a-1$ other vertices of level $i$. These are precisely the equalities needed for the equation for $x_i$.

Put $y=h-x$ off $S$. On $L_{<r}$, $0\le y\le\lambda \Pi_S y+\one_{\rm exc}$, with the last term the indicator of the exceptional vertices. The weighted column sums of $\Pi_S$ satisfy $\sum_v d(v)\Pi_S(v,u)\le d(u)$. Let $\bar y=\sum_{v\notin S}d(v)y_v$. Summing on $L_{<r}$ and adding the contribution from $L_{\ge r}$ gives
\[
 \bar y\le\lambda\bar y+\sum_{v\ {\rm exceptional}}d(v)+\tau\Omega.
\]
Consequently
\begin{equation}\label{eq:residual}
 \sum_{v\notin S}d(v)|h_v-x_v|=\mathrm O(\Omega),\qquad
 \sum_{v\notin S}d(v)|F(x)_v-x_v|=\mathrm O(\Omega).
\end{equation}
The second estimate follows from $F(h)=h$ and the same column bound.

The obstruction lies in the outer layer. Remove from consideration the vertices of $L_{\ge r}$ adjacent to an exceptional vertex. Their total degree is $\mathrm O(\Omega)$. At each remaining $v\in L_{\ge r}$,
\[
 F(x)_v-x_v=\lambda(x_{r-1}-\tau)\bigl(A_v-A_r(\tau)\bigr)
 \qquad\text{for some }A_v\in\mathcal A_r\cup\{0\}.
\]
For $r=1$, $A_v$ is the fraction of edges meeting $S$. For $r\ge2$, every edge from $v$ to $L_{r-1}$ contains just one vertex of that layer, by the equality conditions there. This gives the sum defining $A_v$. If there is no such edge we take $A_v=0$. In the uniform regular case $d=\Delta$ and every edge has size $\rho$, so the nonzero choices reduce to $\mathcal A_r^{\rm reg}$.

Let $\mathcal B$ denote the relevant finite set. If $A_r(\tau)\notin\mathcal B$, then at each remaining vertex the absolute residual is at least
\[
 \delta=\lambda(x_{r-1}-\tau)\,
 \operatorname{dist}\bigl(A_r(\tau),\mathcal B\cup\{0\}\bigr)>0 .
\]
Thus \eqref{eq:residual}, together with the degree bound for the discarded vertices, gives $\vol(L_{\ge r})\le C_*\Omega$ for a constant $C_*$ depending only on the fixed parameters. But \eqref{eq:layers} gives
\[
 \vol(L_{\ge r})\ge(\Phi_\tau-M_{r-1})\vol(S)-\Omega.
\]
Combining the two inequalities gives the claimed gap with $\eta=(\Phi_\tau-M_{r-1})/(1+C_*)>0$.

It remains to realise the allowed values. For $r=1$, write $A_1(\tau)=k/d$. Take $m$ sources of degree $\Delta$ and $a\Delta m/k$ other vertices of degree $d$. Give each of the latter $k$ edges with one source and $a$ non-sources, and, if $d>k$, also $d-k$ edges wholly among non-sources, all of size $\rho$. For a large enough multiple $m$ of $k\rho$, \cref{lem:switch} applies. The support off the sources is $\tau$, and the volume ratio is $1+a d/k=\Phi_\tau$.

For $r\ge2$ take disjoint full trees of depth $r-1$ as in \cref{thm:volume}. Write $P$ for their leaves and $S$ for their roots. Choose $d,k_s$ giving $A_r(\tau)$ and introduce a set $Q$ with
\[
                 |Q|\sum_{s=1}^a k_s/s=b|P|.
\]
We want $|Q|k_s/s$ edges with one vertex in $P$ and $s$ in $Q$, giving each point of $Q$ exactly $k_s$ incidences of this type. Partition $P$ into classes of sizes $|Q|k_s/(sb)$, giving every vertex in the $s$th class $b$ edges of that type. If $d>\sum_s k_s$, give each point of $Q$ its remaining $d-\sum_s k_s$ incidences in pairs within $Q$. Scaling the number of trees makes all counts integral, the last degree sum even and every nonzero total sufficiently large for \cref{lem:switch}.

For the uniform regular case take $d=\Delta$ and, when $r\ge2$, use only $k_a=k$ with all other $k_s=0$. Complete the remaining incidences in $Q$ by edges of size $\rho$ in place of pairs, scaling once more for divisibility by $\rho$.

In each construction for $r\ge2$ the proposed values $x_i$ solve all interior equations. On $Q$ the equation is exactly \eqref{eq:alpha}. All inner layers are full, $C=a\vol(S)$, and $g$ vanishes on $L_{<r}$ while $h=\tau$ on $L_{\ge r}$. Hence \eqref{eq:dual} and \eqref{eq:weight-bound} give equality in the volume bound.
\end{proof}

Return to the graphs of \cref{ex:radius}, with $\Delta=3$ and $\lambda=1/4$. On $1/118\le\tau<1/10$ we have $x_1=(1+2\tau)/12$ and $A_2(\tau)=36\tau/(1-10\tau)$. Thus the four fractions $1/3,1/2,2/3,1$ give exactly four thresholds for equality,
\[
                    1/118,\quad 1/82,\quad 1/64,\quad 1/46 .
\]
For cubic graphs the admissible fractions are $1/3,2/3,1$, so the second threshold is lost. At $1/82$ even a sequence of cubic graphs cannot approach the bound.

\section{Transversals and multiple domination}\label{sec:incidence}

For domination one incident edge meeting $S$ suffices at every vertex outside $S$. For a transversal every incident edge must meet $S$. Between the two, the relevant quantity is the proportion of missed edges. The smallest possible support under a bound on this proportion is attained when all non-sources have the same support. The largest possible support at a vertex violating the bound requires a different calculation, since a poor first draw can be followed by a better one.

Let $p_v(S)$ denote the fraction of edges at $v$ missed by $S$, so $p_v(S)=0$ on $S$. For $0\le p<1$ let $\Gamma_p$ be the least size of a set with $p_v(S)\le p$ for all $v$. Then $\Gamma_0=\tr$, and $\Gamma_{1-1/\Delta}=\gamma$ since $d(v)\le\Delta$. With $\theta$ as in \cref{thm:dom-sharp} put
\[
 \Xlo(p)=\frac{\lambda(1-p)}{1-\lambda p},\qquad
 \xi=\frac{\lambda}{\Delta(\rho-1)-\lambda(\rho-2)},\qquad
 \Xup(p')=\frac{\lambda(1-p'+p'(1-\xi)\theta)}{1-\lambda p' \xi}.
\]
Here $0<\xi<1$. The two equations
\begin{equation}\label{eq:star}
 y=\frac{\lambda}{\Delta}\left(\Delta-1+\frac{(\rho-2)y+x}{\rho-1}\right),
 \qquad x=\lambda(1-p'+p'y)
\end{equation}
give $y=(1-\xi)\theta+\xi x$ and $x=\Xup(p')$. They describe a centre of support $x$ with a fraction $p'$ of missed edges, whose neighbours on those edges have support $y$. In particular $\Xup(1/\Delta)=\theta$, and $\Xup$ is strictly decreasing, since the derivative has the sign of $(1-\xi)\theta+\lambda\xi-1<0$.

\begin{lemma}[Local comparison]\label[lemma]{lem:local}
If $p_v(S)\le p$ for all $v$, every support is at least $\Xlo(p)$. If $p_v(S)>0$, then $h_v^S\le \Xup(p_v(S))$.
\end{lemma}
\begin{proof}
The first assertion is immediate for $S=V$. Otherwise, at a non-source of least support $x$ we have $x\ge\lambda(1-p+px)$, which is the first assertion. For the second fix a missed edge $e$ through $v$, and write $x=h_v^S$ and $y=\max_{u\in e\setminus\{v\}}h_u^S$. The largest support $x'$ on $e$ satisfies $x'\le\lambda(\Delta-1+x')/\Delta$, so $x'\le\theta$. If $y\le x$, then $y\le(1-\xi)\theta+\xi x$. Otherwise, at a vertex attaining $y$ the contribution of $e$ is at most $((\rho-2)y+x)/(\rho-1)$, since $|e|\le\rho$ and $y>x$. Bounding every other contribution by one gives $y\le(1-\xi)\theta+\xi x$ again. Consequently $x\le\lambda\bigl(1-p_v(S)+p_v(S)((1-\xi)\theta+\xi x)\bigr)$, as required.
\end{proof}

\begin{proposition}[Fractions of missed edges]\label[proposition]{thm:fractions}
Let $p<p'$ be consecutive in the increasing list of distinct fractions $i/d$ with $0\le i\le d\le\Delta$ and $d\ge1$. On hypergraphs of degree at most $\Delta$ and rank at most $\rho$, the exact interval on which feasibility is always equivalent to $p_v(S)\le p$ for all $v$ is
\[
                         \Xup(p')<\tau\le \Xlo(p).
\]
It is also the exact interval on which always $\dint=\Gamma_p$.
\end{proposition}
\begin{proof}
A violation gives some $p_v(S)\ge p'$, so \cref{lem:local} proves sufficiency. For $p=i/d$, the complete graph $K_{d+1}$ has $\Gamma_p=d-i$. With $d-i$ sources the other vertices all have support $\Xlo(p)$. By symmetry and monotonicity no set of this size or smaller is feasible when $\tau>\Xlo(p)$.

For $\tau\le \Xup(p')$ write $p'=j/d$ with $1\le j\le d\le\Delta$. Give a centre $v$ precisely $j$ edges of size $\rho$, otherwise disjoint. To each other vertex of these edges attach $\Delta-1$ new edges, and to $v$ attach $d-j$ new edges. Each attached edge consists of its old vertex, one new source and $\rho-2$ fresh vertices. At each source add one more edge containing that source and $\rho-1$ new vertices. The hypergraph is linear and has degrees at most $\Delta$. The centre and its first neighbours have supports $x,y$ in \eqref{eq:star}. All remaining non-sources have support $\lambda$. Since $p'\ge1/\Delta$, we have $x\le\theta$ and $y\ge x$. Thus $S$ is feasible. Any set with all missed fractions at most $p$ must meet each last edge, because that edge contains a vertex of degree one and $p<1$. These $|S|$ edges are disjoint and avoid the $j$ original edges. A set of size at most $|S|$ meeting all last edges therefore leaves $v$ with missed fraction at least $p'$. Hence $\Gamma_p>|S|\ge\dint$.
\end{proof}

In particular, taking $p=0$ and $p'=1/\Delta$ gives the exact interval $\theta<\tau\le\lambda$ for transversals. On $K_{\Delta+1}$, leaving two non-sources gives both support $\theta$.

Without a rank bound replace $\Xup(p')$ by $\Xup_\infty(p')=\lambda(1-p'+p'\theta)$. For $p'>1/\Delta$ the lower endpoint is now included, since $\Xup(p')<\Xup_\infty(p')$ for every finite rank and $\Xup(p')\to \Xup_\infty(p')$ as $\rho\to\infty$. At $p'=1/\Delta$ the endpoint remains excluded. The choice $p'=1$ recovers \cref{thm:dom-sharp}.

For an integer $j\ge1$, a set is \emph{$j$-dominating} if each vertex outside it lies in at least $j$ distinct edges that meet the set. Write $\gamma_{[j]}$ for its minimum size. On graphs this is the notion of Fink and Jacobson~\cite{fink1985}. For a spectral approach to domination in hypergraphs see~\cite{rodriguez2009}. On $\Delta$-regular hypergraphs a set is $(\Delta-t)$-dominating exactly when all missed fractions are at most $t/\Delta$, so only fractions with denominator $\Delta$ are needed.

\subsection{Regular hypergraphs}\label{subsec:regular}

\begin{theorem}[Multiple domination]\label{thm:staircase}
Let $0\le t\le\Delta-1$ be an integer and put $j=\Delta-t$. On $\Delta$-regular hypergraphs of rank at most $\rho$, each of the following holds universally exactly on the interval
\[
              \Xup\Bigl(\frac{t+1}\Delta\Bigr)<\tau\le\Xlo\Bigl(\frac t\Delta\Bigr) .
\]

\textup{(i)} The feasible sets are precisely the $j$-dominating sets.

\textup{(ii)} The minimum sizes satisfy $\dint=\gamma_{[j]}$.

\noindent The interval is unchanged on restricting to linear $\rho$-uniform $\Delta$-regular hypergraphs. It is nonempty precisely when $\lambda((\rho-1)t^2-1)<\Delta(\rho-1)$.

With unrestricted rank the interval is $\theta<\tau\le\lambda$ for $t=0$ and
$\Xup_\infty((t+1)/\Delta)\le\tau\le\Xlo(t/\Delta)$ for $t\ge1$. The latter is nonempty precisely when $\lambda t^2\le\Delta$.
\end{theorem}

\begin{proof}
For sufficiency apply \cref{lem:local}. A violation of the bound $t/\Delta$ gives a missed fraction of at least $(t+1)/\Delta$. We prove necessity for the minima in the smaller class. The case $j=1$ is \cref{thm:distance-recovery} at $r=1$, since $\Xup(1)=D_1$ and $\Xlo((\Delta-1)/\Delta)=U_1$.

For the upper endpoint, take the $r=1$ construction of \cref{thm:attain} with $k=j$, $d=\Delta$ and $\tau=\Xlo(t/\Delta)$. It has $m$ sources and $m'=a\Delta m/j$ other vertices. The sources form a $j$-dominating set. Every $j$-dominating set $S'$ satisfies $j(m+m'-|S'|)\le a\Delta|S'|$ by counting incidences on the edges meeting $S'$. Thus $\gamma_{[j]}=m$. Since the volume bound is attained and $\Phi_\tau$ is strictly decreasing in $\tau$, raising the threshold forces more than $m$ sources.

We turn to the lower endpoint. For $t=0$ apply the construction just given with $\Delta-1$ in place of $j$, so $m'=a\Delta m/(\Delta-1)$. It gives support $\theta$ off the sources, whereas a transversal must have more than $m$ vertices since $\Delta m'>a\Delta m$. We may now assume $2\le j\le\Delta-1$ and
\[
           \tau\le\min\{\Xlo(t/\Delta),\Xup((t+1)/\Delta)\}.
\]
We want a centre with just $j-1$ incident edges meeting the sources. To ensure that no choice of the same size can repair the deficiency, we modify the preceding construction so that it can be attached to the centre and still requires $m$ choices inside it.

Take $m$ sufficiently large with $m\equiv1\pmod j$, and define $m',\ell',\ell$ by
\[
 a(\Delta m-1)=jm'+\ell',\quad0\le\ell'<j,\qquad
 \ell\equiv tm'-\ell'\pmod\rho,\quad0\le\ell\le a .
\]
Take disjoint sets $P,Q$ of sizes $m,m'$. Give one point $s_0\in P$ degree $\Delta-1$ and the others degree $\Delta$, using one point of $P$ and $a$ of $Q$ per such edge. Give $\ell'$ points of $Q$ exactly $j+1$ of these edges and all other points of $Q$ exactly $j$. Complete degrees in $Q$ by edges wholly in $Q$, leaving one incidence free at each of $\ell$ further points of $Q$. There are $tm'-\ell'-\ell$ incidences to insert, a multiple of $\rho$. All prescriptions are nonnegative since $t\ge1$, and \cref{lem:switch} applies.

Suppose each missing incidence is filled by an edge meeting this copy of $P\cup Q$ only at the deficient vertex. We claim that every $j$-dominating set $S'$ has at least $m$ points in the copy. Count $j$ units for each point of $Q$. A point in $S'$ supplies its own $j$ units, and at a point outside $S'$ each of $j$ distinct edges meeting $S'$ supplies one unit, charged to a chosen point on that edge. At most $\ell$ units can come from outside. A chosen point of $P$ supplies at most $a\Delta$ units. A chosen point of $Q$ supplies at most
\[
               j+j(a-1)+(\Delta-j)a=a\Delta,
\]
since at least $j$ of its edges contain a point of $P$. Hence
\[
 a\Delta|S'\cap(P\cup Q)|\ge jm'-\ell
      =a\Delta m-(a+\ell'+\ell) >a\Delta(m-1).
\]
Indeed $a+\ell'+\ell\le2a+j-1\le a\Delta$, and equality could occur only if $a=1$ and $j=\Delta-1$. Then $m\equiv1\pmod j$ gives $\ell'=0$, so the inequality is strict.

Take $t+1$ edges of size $\rho$ sharing just their centre and otherwise disjoint. At each vertex of this star add enough edges to bring its degree to $\Delta$, using as the other $a$ vertices of each edge the points $s_0$ of $a$ fresh copies of the construction. As before, take $\rho$ copies of the whole and join corresponding deficient points of $Q$ by single edges. This preserves linearity and completes all degrees.

Take as sources the union of the sets $P$. Every missed edge through a point of $Q$ lies entirely in the union of the sets $Q$. Applying the minimum argument of \cref{lem:local} on that union gives support at least $\Xlo(t/\Delta)$. On each star the minimum is $\Xup((t+1)/\Delta)$ by \eqref{eq:star}. The selection is therefore feasible. A $j$-dominating set of at most this size would have no point left for any star, leaving just $j-1$ possible edges at its centre. This proves necessity.

Finally, we determine when the interval is nonempty. Subtraction gives, with $a=\rho-1$,
\[
 \Xlo\Bigl(\frac t\Delta\Bigr)-\Xup\Bigl(\frac{t+1}\Delta\Bigr)=
 \frac{\Delta\lambda(1-\lambda)(\Delta a+\lambda-\lambda a t^2)}
 {(\Delta-\lambda t)\{\Delta(\Delta a-\lambda(a-1))-\lambda^2(t+1)\}}.
\]
The denominator is positive since $\lambda \xi(t+1)/\Delta<1$. The rank-free assertion follows by the same limit and strictness argument as above, using
\[
 \Xlo\Bigl(\frac t\Delta\Bigr)-\Xup_\infty\Bigl(\frac{t+1}\Delta\Bigr)
 =\frac{\lambda(1-\lambda)(\Delta-\lambda t^2)}{(\Delta-\lambda t)(\Delta-\lambda)} .
\]

The examples just constructed exist at every finite rank, so the limiting endpoints are sharp as well.
\end{proof}

\section{Jump thresholds on regular graphs}\label{sec:cubic}

Fix $\Delta\ge3$ and $0<\lambda<1$. Recall $J_k(G)$ and $\J$ from \cref{sec:intro}. Monotonicity in $S$ gives $\dint(G)\le k$ exactly when $\tau\le J_k(G)$. Thus $\J$ consists of the right endpoints of the steps of the source number on finite connected $\Delta$-regular graphs, including $J_{|V(G)|-1}(G)=\lambda$. Let $\mathcal T$ consist of the values $\min_v h_v^S$ for individual nonempty proper sets $S$ on the same graphs. Clearly $\J\subseteq\mathcal T$. We show that the two sets agree near $\lambda$ and that even the smaller one has intervals in its closure near zero.

\subsection{The path thresholds}\label{subsec:paths}

Let $G$ be a $\Delta$-regular graph with $\Delta\ge3$. For $\rho=2$ and $t=2$ the interval in \cref{thm:staircase} is $D_*<\tau\le U_*$, where
\[
 D_*=\Xup\Bigl(\frac3\Delta\Bigr),\qquad U_*=\Xlo\Bigl(\frac2\Delta\Bigr)=\frac{\lambda(\Delta-2)}{\Delta-2\lambda}.
\]
It is never empty, since $3\lambda<\Delta$. For cubic graphs $D_*=D_1=2\lambda^2/(3-\lambda^2)$ and $U_*=U_1=\lambda/(3-2\lambda)$. Above $D_*$ a feasible set is $(\Delta-2)$-dominating, so every component of $G-S$ is a path or a cycle. A vertex on a cycle has exactly $\Delta-2$ neighbours in $S$. The same holds in the interior of a path, but its ends have extra neighbours in $S$. The effect of these extra neighbours is least at the middle of the path. It is this dependence on the order of the path that produces infinitely many thresholds.

Put $\alpha=\arcosh(\Delta/(2\lambda))$ and for $j\ge1$ define
\begin{equation}\label{eq:forest}
 H_j=U_*+\frac{1-U_*}{\cosh((j+1)\alpha/2)}\cdot
 \begin{cases}1& j\text{ odd},\\ \cosh(\alpha/2)& j\text{ even}.\end{cases}
\end{equation}
A \emph{linear forest} is a disjoint union of paths, where an isolated vertex is a path of order one. Write $\lf_j(G)$ for the largest order of an induced linear forest of $G$ with at most $j$ vertices in each component.

\begin{theorem}[Path thresholds]\label{thm:forest}
We have $H_1=\lambda$, $H_2=\Xlo(1/\Delta)$, $H_3=\Xup(2/\Delta)$, and $H_j\downarrow U_*$ strictly. For $D_*<\tau\le\lambda$ and every $\Delta$-regular graph $G$,
\[
 \dint(G)=
 \begin{cases}
 \gamma_{[\Delta-2]}(G)&D_*<\tau\le U_*,\\
 |V(G)|-\lf_j(G)& H_{j+1}<\tau\le H_j,\quad j\ge1 .
 \end{cases}
\]
In the second case the feasible sets are exactly the complements of the vertex sets of induced linear forests with all components of order at most $j$. For every $j\ge1$ there is a $\Delta$-regular graph of order $(2\Delta-2)j+2$ on which the minimum increases strictly as the threshold passes $H_j$.
\end{theorem}
\begin{proof}
The first case is \cref{thm:staircase}. Let $\tau>U_*$ and let $S$ be feasible. A cycle component of $G-S$ has constant support $U_*$ by uniqueness, and is excluded. On a path component of order $j$ the equations, including the isolated-vertex case, are
\[
 x_0=x_{j+1}=1,\qquad \Delta x_i=\lambda(\Delta-2+x_{i-1}+x_{i+1})\quad(1\le i\le j).
\]
Subtracting $U_*$ yields
\[
 x_i=U_*+(1-U_*)\frac{\cosh((i-(j+1)/2)\alpha)}{\cosh((j+1)\alpha/2)}.
\]
Its minimum is $H_j$. Passing from $j$ to $j+1$ lowers the right boundary of the first $j$ positions strictly below $1$, so every old position decreases strictly by the following minimum argument. Subtract the longer solution from the shorter on $0,\ldots,j+1$. The difference is zero on the left, positive on the right and satisfies $\Delta y_i=\lambda(y_{i-1}+y_{i+1})$ inside. A negative minimum is impossible, and an interior zero would propagate to the right boundary. Thus $H_{j+1}<H_j$, and \eqref{eq:forest} gives the limit. Solving the equations for $j\le3$ gives the first three values. For $j=3$ they are the equations \eqref{eq:star} of a centre with two missed edges. Conversely any such collection of paths meets the threshold.

To see that each boundary changes the optimum, suppose $G-S$ is a union of $m$ paths of order at most $j$. Counting edges between $S$ and its complement gives
\begin{equation}\label{eq:cubic-count}
 \Delta|S|\ge(\Delta-2)|V\setminus S|+2m\ge\Bigl(\Delta-2+\frac2j\Bigr)|V\setminus S|,
 \qquad |S|\ge\frac{(\Delta-2)j+2}{(2\Delta-2)j+2}|V|.
\end{equation}
Take $\Delta$ disjoint copies of a path of order $j$. In each copy list the $(\Delta-2)j+2$ incidences missing from degree $\Delta$ in the same order, repeating a vertex as often as its deficit requires. Add as many independent vertices, joining the $i$th to the vertex of the $i$th missing incidence in each copy. This simple $\Delta$-regular graph has order $(2\Delta-2)j+2$. The added vertices give minimum support $H_j$ and attain equality in \eqref{eq:cubic-count}. For $j\ge2$ a higher threshold up to $\lambda$ forces component orders at most $j-1$. The last fraction decreases strictly in $j$, so the lower bound becomes strictly larger. Above $H_1=\lambda$ every vertex is required.
\end{proof}

The interval for $(\Delta-1)$-domination in \cref{thm:staircase} is $(H_3,H_2]$. The intervals $(H_{j+1},H_j]$ for $j\ge3$ partition $(U_*,H_3]$.

It follows that
\begin{equation}\label{eq:discrete}
 \J\cap(U_*,\lambda]=\mathcal T\cap(U_*,\lambda]=\{H_j:j\ge1\}.
\end{equation}
Indeed, the examples in the proof are connected. The endpoint $U_*$ itself is a jump on $K_{\Delta+1}$ with $\Delta-2$ sources.

\subsection{Intervals near zero}\label{sec:limits}

The restriction $\Delta\ge3$ in \cref{thm:jumps} matters. In degree two every connected graph is a cycle. Removing a nonempty proper set leaves paths, so \eqref{eq:forest} with $\Delta=2$ and $U_*=0$ gives all possible minima. These form a sequence tending to zero. In higher degree there is a different answer for every discount, however small.

Although $\J$ is countable, \cref{thm:jumps} gives
\[
 \liminf_{\varepsilon\downarrow0}
 \frac{\operatorname{Leb}(\overline{\J}\cap(0,\varepsilon))}{\varepsilon}>0 .
\]
In fact each interval in the theorem lies in every finite iterated derived set of $\J$. Every point of the interval is a limit of distinct points of $\J$, and the interval itself has no isolated points.

\begin{figure}[t]
\centering
\begin{tikzpicture}[
  x=1cm, y=1cm,
  line width=0.55pt, line cap=round, line join=round,
  v/.style={circle, fill=black, inner sep=0pt, minimum size=2.8pt},
  s/.style={circle, fill=black, inner sep=0pt, minimum size=2.2pt},
  o/.style={circle, draw=black, fill=white, line width=0.6pt, inner sep=0pt, minimum size=3.8pt},
  every node/.style={font=\footnotesize}
]
\begin{scope}
  \draw (1.05,2.65)--(1.05,2.0)--(0.55,1.35)
        (1.05,2.0)--(1.55,1.35)--(1.15,0.7)
        (1.55,1.35)--(1.95,0.7);
  \node[o] at (1.05,2.65){};
  \foreach \p in {(1.05,2.0),(0.55,1.35),(1.55,1.35),(1.15,0.7),(1.95,0.7)}
    \node[v] at \p{};
  \node at (1.05,-0.35){$\mathsf T_0$};
  \draw (3.35,2.65)--(3.35,2.0)--(2.85,1.35)--(2.85,0.05)
        (3.35,2.0)--(3.85,1.35)--(3.85,0.05);
  \node[o] at (3.35,2.65){};
  \foreach \p in {(3.35,2.0),(2.85,1.35),(3.85,1.35),(2.85,0.7),(3.85,0.7),(2.85,0.05),(3.85,0.05)}
    \node[v] at \p{};
  \node at (3.35,-0.35){$\mathsf T_1$};
  \node at (2.2,-0.95){(a)};
\end{scope}
\begin{scope}[xshift=6.0cm]
  \draw (0,1.35)--(0.75,1.35);
  \foreach \y/\s in {1.75/1, 0.95/-1}{
    \draw (0.75,1.35)--(1.45,\y)--(5.0,\y);
    \node at (5.35,\y){$\cdots$};
  }
  \foreach \i/\y/\s/\t in {0/1.75/1/0,1/1.75/1/1,2/1.75/1/1,3/1.75/1/0,
                           0/0.95/-1/1,1/0.95/-1/0,2/0.95/-1/1,3/0.95/-1/0}{
    \begin{scope}[shift={({1.45+1.0*\i},\y)},yscale=\s]
      \draw (0,0)--(0,0.32);
      \ifnum\t=0
        \draw (0,0.32)--(-0.2,0.62) (0,0.32)--(0.2,0.62)--(0.03,0.92) (0.2,0.62)--(0.37,0.92);
        \foreach \p in {(0,0.32),(-0.2,0.62),(0.2,0.62),(0.03,0.92),(0.37,0.92)}\node[s] at \p{};
      \else
        \draw (0,0.32)--(-0.2,0.62)--(-0.2,1.22) (0,0.32)--(0.2,0.62)--(0.2,1.22);
        \foreach \p in {(0,0.32),(-0.2,0.62),(0.2,0.62),(-0.2,0.92),(0.2,0.92),(-0.2,1.22),(0.2,1.22)}\node[s] at \p{};
      \fi
      \node[v] at (0,0){};
    \end{scope}
  }
  \node[o] at (0,1.35){};
  \node[v] at (0.75,1.35){};
  \node at (2.8,-0.95){(b)};
\end{scope}
\begin{scope}[yshift=-4.9cm]
  \draw[densely dashed] (-0.7,1.5)--(0,1.5);
  \draw (0,1.5)--(1,2.25) (0,1.5)--(1,0.75);
  \draw (1,2.25)--(2,3) (1,2.25)--(2,1)
        (1,0.75)--(2,2) (1,0.75)--(2,0);
  \foreach \l in {2,3}\draw (\l,3)--(\l,2) (\l,1)--(\l,0);
  \foreach \j in {0,1,2,3}\draw (2,\j)--(4,\j);
  \draw (4,3)--(4,0) (4,3) to[bend left=30] (4,0);
  \node[v,label={[label distance=1pt]above:$s_0$}] at (0,1.5){};
  \node[v] at (1,2.25){};
  \node[v] at (1,0.75){};
  \foreach \l in {2,3,4}\foreach \j in {0,1,2,3}\node[v] at (\l,\j){};
  \foreach \l in {0,1,2,3}\node at ({1+\l},-0.45){$\l$};
  \node at (2.2,-1.05){(c)};
\end{scope}
\begin{scope}[xshift=6.0cm,yshift=-4.9cm]
  \draw (0,0.25) rectangle (1.6,2.75);
  \node at (0.8,1.5){$\Lambda_n$};
  \foreach \y in {1.75,1.15,0.55}{
    \draw[densely dashed] (1.6,\y)--(2.25,\y);
    \node[right=1.5pt] at (2.25,\y){$1$};
  }
  \draw (1.6,2.35)--(3.12,2.35) (3.78,2.35)--(5.25,2.35);
  \node at (3.45,2.35){$\cdots$};
  \draw (5.25,1.95) rectangle (6.05,2.75);
  \node at (5.67,2.35){$\mathsf T$};
  \foreach \y in {2.35,1.75,1.15,0.55}\node[v] at (1.6,\y){};
  \foreach \x in {2.25,2.85,4.05,4.65,5.25}\node[v] at (\x,2.35){};
  \draw[line width=0.4pt] (2.25,2.56)--(2.25,2.66)--(4.65,2.66)--(4.65,2.56);
  \node at (3.45,2.86){$l$};
  \node at (3.0,-1.05){(d)};
\end{scope}
\end{tikzpicture}
\caption{(a) The trees $\mathsf T_0$ and $\mathsf T_1$ of \cref{lem:response}, with open circles for their parents. (b) Two rays illustrating the construction in \cref{lem:response}. The proof uses a power of two $N$ with $q(N+1)\ge1$. (c) The graph $R_3$ for $\Delta=3$, with the layers of $\Lambda_3$ numbered. (d) The component $K$ in the proof of \cref{thm:jumps}. Here $\mathsf T$ has $N$ rays, its parent is the last of the $l$ path vertices, and the dashed inputs have value $1$.}
\label{fig:gadgets}
\end{figure}
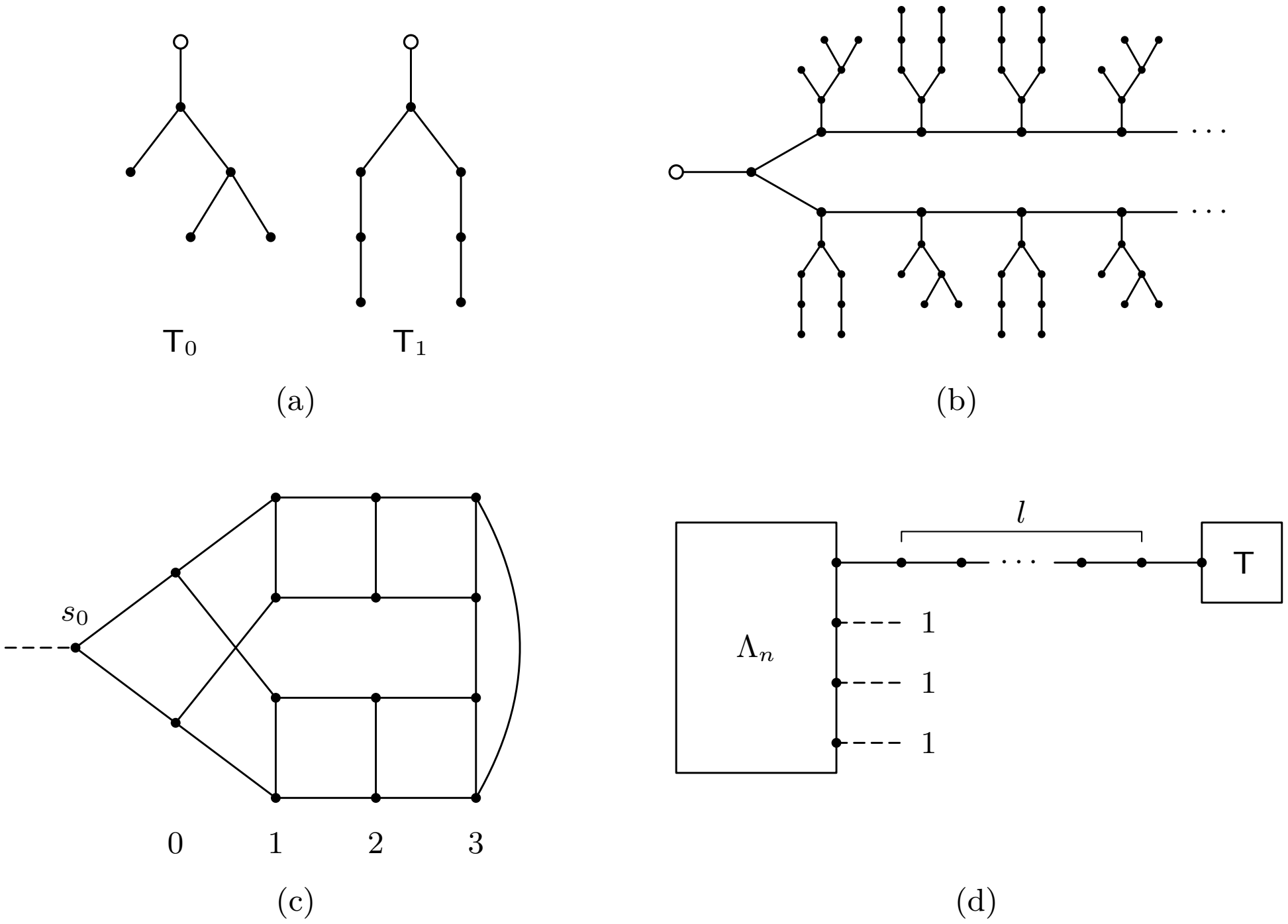

We use two observations. The first gives an interval of possible values at one end of a tree. It is related to the replacement of rooted subtrees in the study of graph spectra~\cite{schwenk}. Here the two subtrees have the same coefficient of the value at the parent, but different constant terms. The second observation makes one such variable value decisive for the optimum. The graphs used are shown in \cref{fig:gadgets}.

\subsection{A tree with a variable boundary value}\label{subsec:branch}

Removing $S$ from a regular graph leaves components, and the least support depends only on these. We look for components whose values can be varied almost continuously. Trees are convenient, since the equations on a tree can be solved one vertex at a time from the leaves. The trees below are ordinary graphs, and they are parts of $G-S$ in a regular graph $G$.

Put $\nu=\lambda/\Delta$. If $K$ is a component outside the sources, each missing incidence leads to a source, so the equations on $K$ are
\begin{equation}\label{eq:component}
 x_v=\nu\left(\Delta-d_K(v)+\sum_{u\sim_K v}x_u\right).
\end{equation}
We use this convention also for graphs of maximum degree at most $\Delta$ before they are completed to regular graphs. On an infinite graph the same contraction gives a unique bounded solution. Changing the graph beyond distance $l$ changes a value by at most $\lambda^l$ if the first $l$ updates agree. This follows by iterating from zero and using the bound $0\le x_v\le1$.

Consider a rooted tree joined by an edge to a parent of prescribed value $x_0\in[0,1]$. Count that edge in the degree of the root. The value at the root is an affine function $\pi x_0+\chi$, with $0\le\pi\le\lambda$ by first hitting the parent.

\begin{lemma}[A fixed multiplier and an interval of responses]\label[lemma]{lem:response}
There is a family of rooted trees of maximum degree three, counting the edge to the parent, whose root values are $\pi x_0+\chi$ for a fixed $\pi$ and all $\chi$ in a nondegenerate closed interval. Their values are limits of those on finite truncations. There is a positive lower bound on all vertex values in the family and its truncations, independent of $x_0\in[0,1]$.
\end{lemma}

\begin{proof}
The substitution $y_v=(1-x_v)/(1-\lambda)$ changes \eqref{eq:component} into
\[
                         y_v=1+\nu\sum_{u\sim_K v} y_u .
\]
The parent is included in the sum at the root. If the child trees have responses $\pi_i y_v+\psi_i$, the response to the parent value $y_0$ is $\pi y_0+\psi$, where
\begin{equation}\label{eq:transfer}
               \pi=\frac{\nu}{1-\nu\sum_i \pi_i},\qquad
               \psi=\frac{1+\nu\sum_i \psi_i}{1-\nu\sum_i \pi_i}.
\end{equation}
The multiplier $\pi$ is unchanged by the substitution. All denominators are positive since there are at most two children and $\pi_i\le\lambda$.

Take the two trees $\mathsf T_0$ and $\mathsf T_1$ of \cref{fig:gadgets}(a), each with two children at its root. In the first, one child is a leaf and the other has two leaf children. In the second, each child starts a path on three vertices, counting the child itself. Applying \eqref{eq:transfer} from the leaves gives
\[
               \pi_0=\pi_1=\frac{\nu(1-2\nu^2)}{1-4\nu^2+2\nu^4}=:\pi,
               \qquad\psi_1-\psi_0=\frac{2\nu^3}{1-4\nu^2+2\nu^4}>0.
\]
For instance, the sums of the child multipliers agree because
$\nu+\nu/(1-2\nu^2)=2\nu(1-\nu^2)/(1-2\nu^2)$.

At each vertex $i\ge1$ of a ray starting at the parent $0$, hang one of the two trees by its root, as in \cref{fig:gadgets}(b). Write $\iota_i\in\{0,1\}$ for the choice. The ray equations become
\[
       (1-\nu\pi)y_i=\nu(y_{i-1}+y_{i+1})+1+\nu\psi_{\iota_i}.
\]
Let $q\in(0,1)$ satisfy $q+q^{-1}=\nu^{-1}-\pi$. Since $\nu<1/3$, the formula for $\pi$ gives $\pi<1/2$. Hence $q+q^{-1}>5/2$ and such a root exists, with $q<1/2$. Multiply by $q^i/\nu$ and sum over $i\ge1$. All interior terms cancel, giving
\[
            y_1=q y_0+\sum_{i\ge1} q^i(\nu^{-1}+\psi_{\iota_i}).
\]

Now join $N$ such rays to the $N$ terminal positions of a complete binary tree, taking $N$ a power of two with $q(N+1)\ge1$. In particular $N\ge2$. More precisely, replace each leaf by the first vertex of its ray. By \eqref{eq:transfer}, the multiplier at the root is fixed and the constant term is a fixed number plus a common positive multiple of
\[
                  \sum_{i\ge1}q^i n_i,\qquad n_i\in\{0,\ldots,N\}.
\]
Indeed $n_i$ counts the rays with $\iota_i=1$, and every sequence of counts is possible. These sums fill $[0,Nq/(1-q)]$. The images of this interval under $z\mapsto q(k+z)$ for integers $0\le k\le N$ cover it, since successive images overlap or touch. Iterating the choice of an image gives the required expansion. Returning to $x=1-(1-\lambda)y$ reverses the order of the endpoints and proves the interval assertion.

Cutting all rays after the same number of vertices gives finite trees with root responses converging uniformly in $x_0$. Every vertex is within a bounded distance, depending only on the binary tree, of a vertex having a missing incidence. Following a shortest route to such a vertex and then taking that incidence gives the uniform positive lower bound.
\end{proof}

\subsection{Forcing the minimum}\label{subsec:forcing}

We need a graph with a small minimum value and a specified set of vertices at which it can be joined to the rest of the construction. Put $\mu=1$ for odd $\Delta$ and $\mu=2$ for even $\Delta$, and set $\omega=\Delta-\mu$. Thus $\omega$ is even and $\omega\ge2$.

For $n\ge1$ form a graph $\Lambda_n$ with layers $0,\ldots,n$. Layer zero consists of $\omega$ vertices inducing a complete graph with a perfect matching removed. Give each of them $\mu+1$ distinct children, all different, forming layer one of size $\sigma=\omega(\mu+1)$. All subsequent layers have size $\sigma$, and consecutive positive layers are joined by perfect matchings. Within each positive layer put a regular graph of degree $\Delta-2$, except in the last layer where the degree is $\Delta-1$. These graphs exist since $\sigma$ is even and $\sigma\ge\Delta$. One may use cyclic distances, adding the antipodal matching for odd degrees. Choose the last layer connected. For $n\ge2$ also choose the first positive layer connected if $\Delta\ge4$, by including cyclic distance one. For $\Delta=3$ and $n\ge2$ match the two children of one vertex of layer zero to the two children of the other. All degrees are $\Delta$ except at layer zero, where every vertex has degree $\Delta-1$. We call these $\omega$ vertices the entrances.

Supply value $1$ at every missing incidence and let $\phi_i$ be the common support in layer $i$. The layer equations give a solution, so uniqueness justifies the common values. Write $m_n=\min_i \phi_i$. For $\kappa=\nu^{-1}-(\Delta-2)>2$,
\[
 \phi_{n-1}=(\kappa-1)\phi_n,\qquad
 \phi_{i-1}=\kappa\phi_i-\phi_{i+1}\quad(1\le i<n).
\]
Thus $m_n=\phi_n$. In fact $\phi_0=C_n m_n$, where $C_0=1$, $C_1=\kappa-1$ and $C_{i+1}=\kappa C_i-C_{i-1}$. The sequence $C_i$ increases to infinity and $C_{i+1}\le\kappa C_i$. Since $\nu\le\phi_0\le\lambda$,
\begin{equation}\label{eq:scale}
       m_n\longrightarrow0,\qquad m_{n+1}\ge\frac{\nu}{\lambda\kappa}m_n .
\end{equation}

Join a new vertex $s_0$ to all entrances of $\Lambda_n$, leaving $\mu$ edges at $s_0$ for connections outside. We call the resulting graph $R_n$ (see \cref{fig:gadgets}(c)). If $s_0$ is a source, the minimum on $\Lambda_n$ is $m_n$. If $R_n$ contains no source, the exterior can do no better than give $1$ on all $\mu$ edges. Since a common input $z$ at the entrances scales the values on $\Lambda_n$ by $z$, the value at $s_0$ is then at most
\[
       \zeta_n=\frac{\nu\mu}{1-\nu\omega\phi_0},\qquad
       \nu\mu\le\zeta_n\le\frac{\nu\mu}{1-\nu\omega\lambda}< U_* .
\]
For the strict inequality we use
$\nu\mu/(1-\nu\omega\lambda)<\nu\mu/(1-\nu\omega)\le U_*$. Since $\mu+\omega=\Delta$ and $\nu=\lambda/\Delta$, clearing denominators reduces the last inequality to $\lambda(\omega-2)\le\omega-2$. In particular a threshold above $\zeta_n m_n$ requires a source in each copy of $R_n$.

\begin{lemma}[Forcing a jump]\label[lemma]{lem:force}
Let $K$ be finite and connected with at least one missing incidence and maximum degree at most $\Delta$. If the minimum $m(K)$ in \eqref{eq:component} satisfies
\[
                         \zeta_n m_n<m(K)\le m_n ,
\]
then $m(K)\in\J$.
\end{lemma}
\begin{proof}
Take $\mu$ copies of $K$. For each missing incidence take a separate $R_n$ and join its $s_0$ to the corresponding vertex in each copy of $K$. This gives a connected simple $\Delta$-regular graph. Put $k=\sum_{v\in V(K)}(\Delta-d_K(v))$. There are exactly $k$ copies of $R_n$. Selecting their $k$ vertices $s_0$ gives minimum $m(K)$. Any placement of at most $k$ sources with strictly larger minimum would need one source in each $R_n$, leaving none for the copies of $K$. Their boundary values cannot exceed $1$, so comparison bounds their minimum by $m(K)$. Hence $J_k=m(K)$.
\end{proof}

\begin{proof}[Proof of \cref{thm:jumps}]
Take a fresh $\Lambda_n$ and replace one of its $\omega$ inputs by a path of $l$ vertices followed by a tree from \cref{lem:response}. The other $\omega-1$ inputs retain value $1$. Call the resulting component $K$ (see \cref{fig:gadgets}(d)). We allow either the infinite tree or a finite truncation. We shall choose $l$ independently of $n$ so that the new input, the value at the first path vertex, exceeds $\zeta_n$.

Write $\zeta=\zeta_n$. First prescribe the value $\zeta\phi_0$ at the entrance adjoining the path. If the far end of the path has boundary value $\zeta$, the constant $\zeta$ is a subsolution on the path. At ordinary positions this follows from $\zeta<U_*$. At the first position the excess in the update is
\[
 \nu(\Delta-2+\zeta\phi_0+\zeta)-\zeta
    =\nu\big((\omega-2)(1-\zeta\phi_0)+\zeta(1-\phi_0)\big)
    \ge\nu^2\mu(1-\lambda)>0,
\]
using $\zeta=\nu(\mu+\omega\zeta\phi_0)$. Changing the far boundary to zero lowers the value at the first position by $\zeta$ times the discounted probability of reaching the far end before the entrance. This is less than $\lambda^l$, since at least $l$ steps are needed. Choose $l$ so that $\lambda^l$ is smaller than the displayed lower bound. With the entrance fixed at $\zeta\phi_0$ the actual attached tree therefore gives first value greater than $\zeta$. Combining this solution with $\zeta\phi_i$ on $\Lambda_n$ gives a subsolution on $K$. Every input to $\Lambda_n$ now exceeds $\zeta$, so comparison gives values strictly above $\zeta\phi_i$ there. They are strictly below $\phi_i$, because the first path value is at most $\lambda$. Only the nonnegativity of the values on the tree was used, so these bounds hold for the infinite tree and for every truncation.

The path and tree have a uniform positive lower bound, since $l$ is fixed and every path vertex has a missing incidence. For sufficiently large $n$, the minimum on $K$ is therefore on $\Lambda_n$ and lies in $(\zeta m_n,m_n)$. By \cref{lem:force}, each finite truncation gives a jump. The minima for the infinite trees belong to $\overline{\J}$ by convergence on the finite graph $\Lambda_n$.

It remains to bound the length of the resulting interval. Let the constant term in the tree response range over $[\chi_0,\chi_1]$ with $\chi_1>\chi_0$. After eliminating the tree we have an affine system on $\Lambda_n$ and the path with a fixed nonnegative matrix of row sums at most $\lambda$. The values depend continuously and increasingly on the constant term. Increasing it from $\chi_0$ to $\chi_1$ increases the first path value by at least $\nu^l(\chi_1-\chi_0)$, by following the path back from the tree.

By the choice of edges in layer one, any two entrances are at distance at most $\sigma+2$ for $n\ge2$. Propagating the increase from the first path vertex shows that each entrance gains at least $c_0=\nu^{l+\sigma+3}(\chi_1-\chi_0)$. On the positive layers the increments satisfy the homogeneous equations with the entrance increments as boundary values. These are at least $c_0\ge c_0\phi_0$, so comparison with $c_0\phi_i$ gives an increase of at least $c_0m_n$ throughout $\Lambda_n$. The minimum, being continuous, therefore ranges over a closed interval of length at least $c_0m_n$ in $(0,m_n]$.

Finally choose the first $n$ with $m_n<\varepsilon$. For sufficiently small $\varepsilon$ this $n$ is large, and \eqref{eq:scale} gives $m_n\ge\nu\varepsilon/(\lambda\kappa)$. Taking $c=c_0\nu/(\lambda\kappa)$ proves the theorem.
\end{proof}

\section{Further questions}\label{sec:conclusion}

For fixed degree, rank and discount, \cref{thm:attain} determines when the supremum of $\vol(V)/\vol(S)$ over feasible sets equals $\Phi_\tau$. At the other thresholds, is this supremum attained on a finite hypergraph? Even for regular graphs, a description of the extremal last two layers would go beyond the volume count.

By \eqref{eq:discrete} the largest limit point of $\J$ is $U_*$. By \cref{thm:jumps} its closure contains intervals arbitrarily close to zero. Does it contain $[0,\varepsilon]$ for some $\varepsilon>0$? The construction gives intervals on comparable scales, but does not show that successive intervals overlap.

\section*{Data availability}\label{sec:data}
Data sharing is not applicable to this article, as no datasets were generated or analysed during the current study.

\end{document}